\documentclass[12pt]{amsart}

\usepackage[T1]{fontenc}
\usepackage{lmodern}
\usepackage[margin=1.1in]{geometry}
\usepackage{setspace}
\usepackage{amsmath,amssymb,amsthm}
\usepackage{booktabs}
\usepackage[hidelinks]{hyperref}

\newtheorem{theorem}{Theorem}[section]
\newtheorem{proposition}[theorem]{Proposition}
\newtheorem{lemma}[theorem]{Lemma}
\newtheorem{corollary}[theorem]{Corollary}
\theoremstyle{remark}
\newtheorem{remark}[theorem]{Remark}

\DeclareMathOperator{\Irr}{Irr}
\DeclareMathOperator{\cd}{cd}
\DeclareMathOperator{\GL}{GL}
\DeclareMathOperator{\SL}{SL}
\DeclareMathOperator{\Core}{Core}
\newcommand{\C}{\mathbb C}
\newcommand{\F}{\mathbf F}
\newcommand{\normal}{\unlhd}

\title[Consecutive degrees and Fitting height]{Consecutive Largest Character Degrees and Extremal Fitting Height}
\author{Kunyu Chen}
\address{School of Mathematics and Statistics, Southwest University, Chongqing, China}
\email{741955910@qq.com}
\date{}
\subjclass[2020]{20C15, 20D10}
\keywords{Finite solvable group, irreducible character degree, Fitting height, character extension, Frattini subgroup}

\begin{document}
\raggedbottom

\begin{abstract}
Let $G$ be a finite solvable group with distinct irreducible complex character degrees $1=d_1<\cdots<d_k$. We prove that if the Fitting height of $G$ is $k-1$ and $d_k-d_{k-1}=1$, then $k\leq4$. The bound is best possible, as shown by $\GL(2,3)$. The principal character-theoretic step establishes that a group with consecutive largest degrees has Fitting height at most three whenever a nonprincipal character of a noncentral minimal normal subgroup extends to its inertia group. Together with Riedl's bound for solvable groups with at least four distinct character degrees, this yields the main theorem by a minimal-counterexample argument. We also obtain extension obstructions and a height bound for split extensions with abelian kernel.
\end{abstract}

\maketitle

\section{Introduction}

For a finite group $G$, let $\Irr(G)$ denote the set of its irreducible complex characters, and put
\[
 \cd(G)=\{\chi(1):\chi\in\Irr(G)\},
 \qquad b(G)=\max\cd(G).
\]
Thus $\cd(G)$ records distinct degrees, without multiplicities. If $G$ is solvable, let $h(G)$ denote its Fitting height, with $h(1)=0$.

The number of distinct character degrees bounds the Fitting height of a finite solvable group. A classical consequence of the Broline--Garrison theorem is
\begin{equation}\label{eq:classical-bound}
 h(G)\leq\vert\cd(G)\vert
\end{equation}
for every finite solvable group $G$; see \cite[Corollary 12.21]{Isaacs1976}. Riedl proved that the presence of at least four distinct degrees improves this estimate to
\begin{equation}\label{eq:riedl-bound}
 h(G)\leq\vert\cd(G)\vert-1
 \qquad\text{if }\vert\cd(G)\vert\geq4;
\end{equation}
see \cite[Corollary B]{Riedl2000}. We study the equality case under the additional assumption that the two largest distinct character degrees are consecutive.

\begin{theorem}\label{thm:main}
Let $G$ be a finite solvable group, and write
\[
 \cd(G)=\{1=d_1<d_2<\cdots<d_k\},\qquad k\geq2.
\]
If $h(G)=k-1$ and $d_k-d_{k-1}=1$, then $k\leq4$. The bound is attained by $\GL(2,3)$, for which
\[
 \cd(\GL(2,3))=\{1,2,3,4\},\qquad h(\GL(2,3))=3.
\]
\end{theorem}

Only the largest two distinct degrees are required to be consecutive; no condition is imposed on the gaps between smaller degrees. The argument does not classify the groups attaining $k=4$.

Our main tool bounds the Fitting height without requiring equality in either estimate above.

\begin{theorem}\label{thm:extension-intro}
Let $G$ be a finite solvable group whose largest two distinct character degrees are $M-1$ and $M$. Suppose that $N$ is a noncentral minimal normal subgroup of $G$. If some nonprincipal character of $N$ extends to its inertia group in $G$, then $h(G)\leq3$.
\end{theorem}

The proof of the main theorem proceeds by a minimal counterexample. When $h(G)\geq4$, Theorem~\ref{thm:extension-intro} puts every noncentral minimal normal subgroup in the Frattini subgroup. Quotienting by a minimal normal subgroup then preserves the Fitting height, whether the subgroup is central or not. The two height estimates force the quotient to have the same degree set as $G$, contradicting minimality.

Section~\ref{sec:preliminaries} collects elementary lemmas. Section~\ref{sec:extension} proves Theorem~\ref{thm:extension-intro} and its consequences, and Section~\ref{sec:main-proof} proves Theorem~\ref{thm:main}. Section~\ref{sec:split} treats split extensions. Section~\ref{sec:examples} gives direct proofs of the examples realizing each possible value $k=2,3,4$.

\section{Preliminaries}\label{sec:preliminaries}

All groups in this paper are finite, and all characters are complex. We use right conjugation, $x^g=g^{-1}xg$, so that $(x^g)^u=x^{gu}$. For $N\normal G$ and $\lambda\in\Irr(N)$, the conjugate character is defined by $\lambda^g(n)=\lambda(n^{g^{-1}})$, and
\[
 I_G(\lambda)=\{g\in G:\lambda^g=\lambda\}.
\]
We write $\Irr(G\mid\lambda)$ for the irreducible characters of $G$ whose restriction to $N$ contains $\lambda$, and $\cd(G\mid\lambda)$ for their degree set. Induction is denoted by $\alpha^G$, restriction by $\chi_H$, and the principal character of $H$ by $1_H$. Characters of a quotient are identified with their inflations. We use standard Clifford theory, Frobenius reciprocity, and Gallagher's theorem as in \cite{Isaacs1976}.

Let $F(G)$ and $\Phi(G)$ denote the Fitting and Frattini subgroups. For a nontrivial solvable group,
\[
 h(G)=1+h(G/F(G)).
\]
We also use the elementary extension inequality $h(G)\leq h(N)+h(G/N)$ for $N\normal G$ with $G$ solvable. It follows by lifting a normal series with nilpotent factors from $G/N$ and adjoining such a series for $N$.

\begin{lemma}\label{lem:degree-comparison}
If $K\leq H$, then $b(H)\leq\vert H:K\vert b(K)$.
\end{lemma}

\begin{proof}
Choose $\chi\in\Irr(H)$ with $\chi(1)=b(H)$ and an irreducible constituent $\delta$ of $\chi_K$. Frobenius reciprocity gives $[\delta^H,\chi]>0$, and hence
\[
 b(H)=\chi(1)\leq\delta^H(1)
 =\vert H:K\vert\delta(1)\leq\vert H:K\vert b(K).
\]
\end{proof}

\begin{lemma}\label{lem:abelian-stabilizer}
Let $H$ be solvable and let $K\leq H$ be abelian, with $m=\vert H:K\vert\geq2$. If
\[
 (1_K)^H=1_H+\rho
 \qquad\text{for some }\rho\in\Irr(H),
\]
then $m$ is a prime power and $h(H)\leq2$.
\end{lemma}

\begin{proof}
Put $A=\Core_H(K)=\bigcap_{g\in H}K^g$. The action of $H/A$ on the right cosets of $K$ is faithful. Frobenius reciprocity shows that $1_H$ has multiplicity one in $(1_K)^H$, so $\rho\neq1_H$. The permutation character has squared norm two. Thus a point stabilizer has two orbits: the fixed point and its complement. The action is doubly transitive and, in particular, primitive.

Set $L=H/A$ and let $R$ be a minimal normal subgroup of $L$. Solvability makes $R$ elementary abelian. Its orbits form an $L$-invariant partition. Primitivity and faithfulness imply that $R$ is transitive. An abelian transitive subgroup in a faithful permutation group is regular: an element fixing one point commutes with a transitive subgroup and therefore fixes every point. Consequently,
\[
 L=R\rtimes T,\qquad T=K/A,\qquad\vert R\vert=m.
\]
In particular, $m$ is a prime power.

If $m=2$, then $K\normal H$, and both $K$ and $H/K$ are abelian, giving $h(H)\leq2$. Suppose that $m>2$. Double transitivity implies $T\neq1$. The normal closure of $T$ in $L$ is nontrivial, so primitivity and faithfulness make it transitive. Since it contains the point stabilizer $T$, it is all of $L$. It follows that the normal closure of $K$ in $H$ is $H$.

Since $K$ is abelian and $A\normal H$ lies in $K$, every conjugate of $K$ centralizes $A$. Hence $A\leq Z(H)$. Let $P$ be the inverse image of $R$ in $H$. Then
\[
 [P,P]\leq A\leq Z(P),
\]
so $P$ is nilpotent. Also $H/P\cong T$ is abelian. Thus $h(H)\leq2$.
\end{proof}

\begin{lemma}\label{lem:common-prime}
Let $G$ be solvable, and let $N$ be a noncentral minimal normal subgroup of $G$, of order a power of $p$. There is a prime $r\neq p$ such that
\[
 r\mid\vert G:I_G(\lambda)\vert
 \quad\text{for every }\lambda\in\Irr(N)\setminus\{1_N\}.
\]
Consequently, $r$ divides the degree of every irreducible character of $G$ whose kernel does not contain $N$.
\end{lemma}

\begin{proof}
The group $N$ is elementary abelian. The nontrivial solvable group $L=G/C_G(N)$ acts faithfully on $N$. Choose a minimal normal subgroup $R$ of $L$, so that $R$ is elementary abelian of order a power of a prime $r$.

If $r=p$, the action of the $p$-group $R$ on $N$ has a nontrivial fixed point subgroup $C_N(R)$. Since $R\normal L$, this subgroup is normal in $G$. Minimal normality of $N$ would give $C_N(R)=N$, contradicting faithfulness. Therefore $r\neq p$.

Let $U$ be the inverse image of $R$ in $G$. Faithfulness implies that $[N,U]\neq1$; minimal normality gives $[N,U]=N$. If $R$ fixes $\lambda\in\Irr(N)$, then $\lambda$ is trivial on $[N,U]$, and hence $\lambda=1_N$. Thus every nonprincipal character of $N$ has an $R$-orbit of length a positive power of $r$ greater than one. Since $R\normal L$, this orbit length divides the corresponding $L$-orbit length, which is $\vert G:I_G(\lambda)\vert$. Clifford theory proves the final assertion.
\end{proof}

\begin{lemma}\label{lem:height-quotients}
Let $X$ be a nontrivial solvable group and let $N\normal X$.
\begin{enumerate}
 \item If $N\leq\Phi(X)$, then $h(X/N)=h(X)$.
 \item If $N\leq Z(X)$ and $X/N\neq1$, then $h(X/N)=h(X)$.
\end{enumerate}
\end{lemma}

\begin{proof}
First suppose $N\leq\Phi(X)$, and let $P/N=F(X/N)$. For any Sylow $p$-subgroup $S$ of $P$, the subgroup $SN/N$ is the unique Sylow $p$-subgroup of the nilpotent group $P/N$, so $SN\normal X$. The subgroup $S$ is also a Sylow $p$-subgroup of $SN$. The Frattini argument yields
\[
 X=SN\,N_X(S)=N\,N_X(S).
\]
If $N_X(S)$ were proper, a maximal subgroup containing it would also contain $N$, and hence $X$, a contradiction. Thus every Sylow subgroup of $P$ is normal in $X$, so $P$ is nilpotent. In particular, $N\leq P\leq F(X)$, and the reverse inclusion after factoring by $N$ gives $F(X)/N=F(X/N)$. Since $X/N\neq1$, the height formula and
\[
 X/F(X)\cong (X/N)/F(X/N)
\]
prove the first assertion.

Now suppose $N\leq Z(X)$ and $X/N\neq1$. Again let $P/N=F(X/N)$. The group $P$ is a central extension of a nilpotent group and is therefore nilpotent, as follows by lifting an upper central series of $P/N$. Thus $N\leq P\leq F(X)$ and, as before, $F(X)/N=F(X/N)$. The same height formula proves the second assertion.
\end{proof}

\section{Character extensions and Fitting height}\label{sec:extension}

We first prove the height bound arising from an extendible character. The key comparison places a multiple of the largest degree of an inertia quotient between $M-1$ and $M$; induction then produces a doubly transitive action with abelian point stabilizer.

\begin{proof}[Proof of Theorem~\ref{thm:extension-intro}]
Let $N$ be a noncentral minimal normal $p$-subgroup of $G$, and choose a nonprincipal $\lambda\in\Irr(N)$ extending to $I=I_G(\lambda)$. Put
\[
 Q=G/N,\qquad K=I/N,\qquad t=\vert G:I\vert=\vert Q:K\vert.
\]
Let $r\neq p$ be the prime supplied by Lemma~\ref{lem:common-prime}. Then $r\mid t$, so $t>1$.

Every irreducible character whose kernel does not contain $N$ has degree divisible by $r$. Since $M-1$ and $M$ are coprime, at least one is not divisible by $r$ and therefore occurs in $Q$. Therefore $b(Q)\geq M-1$. The chosen character $\lambda$ is linear. Gallagher's theorem and the Clifford correspondence give
\begin{equation}\label{eq:clifford-extension}
 \cd(G\mid\lambda)=t\cd(K).
\end{equation}
Together with Lemma~\ref{lem:degree-comparison}, this yields
\begin{equation}\label{eq:top-comparison}
 M-1\leq b(Q)\leq t b(K)\leq M.
\end{equation}

If $b(Q)=M$, then $t b(K)=M$, and hence $r\mid M$. It follows that a character of degree $M-1$ must have $N$ in its kernel. If $b(Q)=M-1$, a character of degree $M$ cannot have $N$ in its kernel, so again $r\mid M$. Since $t b(K)$ is divisible by $r$, it cannot equal $M-1$, and \eqref{eq:top-comparison} gives $t b(K)=M$. In both cases,
\begin{equation}\label{eq:two-conclusions}
 M-1\in\cd(Q),\qquad t b(K)=M.
\end{equation}

Choose $\chi\in\Irr(Q)$ with $\chi(1)=M-1$, and choose an irreducible constituent $\delta$ of $\chi_K$. Frobenius reciprocity gives
\[
 M-1\leq t\delta(1)\leq t b(K)=M.
\]
Since $t>1$ and $t\mid M$, the integer $t\delta(1)$ cannot equal $M-1$. Thus $t\delta(1)=M$. The induced character $\delta^Q$ contains $\chi$ and has degree one larger. Thus
\begin{equation}\label{eq:one-remainder}
 \delta^Q=\chi+\alpha
 \qquad\text{for some linear character }\alpha\text{ of }Q.
\end{equation}
Indeed, if $M>2$, degree comparison gives multiplicity one for $\chi$. If $M=2$, the character $\chi$ is linear, so its restriction is irreducible and Frobenius reciprocity gives the same multiplicity.

Applying reciprocity to $\alpha$ in \eqref{eq:one-remainder} gives $\delta=\alpha_K$. Therefore $\delta(1)=1$, and
\[
 t=M,\qquad b(K)=1,\qquad
 (1_K)^Q=1_Q+\chi\alpha^{-1}.
\]
In particular $K$ is abelian. Lemma~\ref{lem:abelian-stabilizer} gives $h(Q)\leq2$, and $N$ is abelian. Hence $h(G)\leq3$.
\end{proof}

\begin{corollary}\label{cor:obstructions}
Let $G$ be solvable with consecutive largest distinct character degrees, and suppose $h(G)\geq4$. If $N$ is a noncentral minimal normal $p$-subgroup of $G$, then the following hold.
\begin{enumerate}
 \item $N\leq\Phi(G)$.
 \item No nonprincipal character of $N$ extends to its inertia group.
 \item For $1_N\neq\lambda\in\Irr(N)$ and $I=I_G(\lambda)$, every $\theta\in\Irr(I\mid\lambda)$ has degree divisible by $p$, and $p^2\mid\vert I:N\vert$.
 \item There is a prime $r\neq p$, independent of $\lambda$, such that every irreducible character of $G$ whose kernel does not contain $N$ has degree divisible by $pr$.
\end{enumerate}
\end{corollary}

\begin{proof}
The second assertion is the contrapositive of Theorem~\ref{thm:extension-intro}. If $N\nleq\Phi(G)$, choose a maximal subgroup $T$ not containing $N$. Then $G=NT$. Since $N$ is abelian, $N\cap T$ is normal in $G$. Minimal normality yields $N\cap T=1$. Thus $G=N\rtimes T$. For each $\lambda\in\Irr(N)$, its inertia group is $N\rtimes T_\lambda$, and the formula
\[
 \widehat\lambda(nu)=\lambda(n)
 \qquad(n\in N,\ u\in T_\lambda)
\]
defines a linear extension of $\lambda$. This contradicts the second assertion and proves the first.

Fix nonprincipal $\lambda$ and $\theta\in\Irr(I\mid\lambda)$. Since $\lambda$ is invariant and linear, Clifford theory gives $\theta_N=\theta(1)\lambda$. The determinant of a representation affording $\theta$ is a linear character $\eta$ of $I$ with $\eta_N=\lambda^{\theta(1)}$. If $p\nmid\theta(1)$, choose an integer $a$ with $a\theta(1)\equiv1\pmod p$. Then $\eta^a$ extends $\lambda$, contradicting the second assertion. Thus $p\mid\theta(1)$. Taking degrees in the decomposition of $\lambda^I$ gives
\[
 \vert I:N\vert
 =\sum_{\theta\in\Irr(I\mid\lambda)}\theta(1)^2,
\]
so $p^2\mid\vert I:N\vert$. Finally, the Clifford correspondence gives degrees $\vert G:I\vert\theta(1)$, and Lemma~\ref{lem:common-prime} supplies the additional factor $r\neq p$.
\end{proof}

\section{The optimal bound}\label{sec:main-proof}

\begin{proof}[Proof of Theorem~\ref{thm:main}]
Suppose the conclusion is false, and choose a counterexample $G$ of smallest order. Put $k=\vert\cd(G)\vert$. Then
\[
 k\geq5,\qquad h(G)=k-1\geq4.
\]
Let $N$ be a minimal normal subgroup of $G$. If $N\leq Z(G)$, Lemma~\ref{lem:height-quotients}(2) gives $h(G/N)=h(G)$; here $G/N$ is nontrivial because $h(G)\geq4$. If $N\nleq Z(G)$, Corollary~\ref{cor:obstructions}(1) gives $N\leq\Phi(G)$, and Lemma~\ref{lem:height-quotients}(1) gives the same equality. Hence
\begin{equation}\label{eq:quotient-height}
 h(G/N)=k-1\geq4.
\end{equation}

Set $q=\vert\cd(G/N)\vert$. The classical bound \eqref{eq:classical-bound} gives $q\geq4$, so Riedl's bound \eqref{eq:riedl-bound} applies to $G/N$. Thus
\[
 k-1=h(G/N)\leq q-1.
\]
On the other hand, inflation gives $\cd(G/N)\subseteq\cd(G)$, and hence $q\leq k$. Therefore $q=k$, and the inclusion of degree sets becomes
\[
 \cd(G/N)=\cd(G).
\]
Together with \eqref{eq:quotient-height}, this shows that $G/N$ is a smaller counterexample, a contradiction. Thus $k\leq4$.

The calculations in Proposition~\ref{prop:examples} show that $\GL(2,3)$ attains $k=4$, completing the proof of optimality.
\end{proof}

\begin{remark}
The restriction $k\geq5$ in the counterexample argument is essential. If $k=4$, a quotient of height $k-1=3$ need only have three distinct degrees under \eqref{eq:classical-bound}. Riedl's estimate \eqref{eq:riedl-bound} would then be unavailable, so equality of the degree sets would no longer follow. The argument therefore does not exclude the equality example.
\end{remark}

\section{Split extensions with abelian kernel}\label{sec:split}

\begin{theorem}\label{thm:split}
Let $G=V\rtimes H$ be solvable, with $V$ abelian and $[V,H]\neq1$. Suppose the largest two distinct character degrees of $G$ are $M-1$ and $M$. If $b(H)\in\{M-1,M\}$, then
\[
 h(H)\leq2,\qquad h(G)\leq3.
\]
\end{theorem}

\begin{proof}
For $\lambda\in\Irr(V)$, put $J=I_H(\lambda)$ and $a=\vert H:J\vert$. The character $\lambda$ extends to $V\rtimes J$ by taking value one on $J$. Gallagher's theorem and the Clifford correspondence give
\begin{equation}\label{eq:split-comparison}
 \cd(G\mid\lambda)=a\cd(J),\qquad
 b(H)\leq a b(J)\leq M.
\end{equation}

First suppose $b(H)=M-1$. Choose $\lambda$ lying under an irreducible character of $G$ of degree $M$. For this choice $a>1$, since $a=1$ would give $J=H$ and $M\in\cd(H)$. Consequently $a\mid M$, and \eqref{eq:split-comparison} gives $a b(J)=M$. Choose $\chi\in\Irr(H)$ of degree $M-1$ and an irreducible constituent $\delta$ of $\chi_J$. As in the proof of Theorem~\ref{thm:extension-intro}, reciprocity gives
\[
 M-1\leq a\delta(1)\leq M.
\]
The divisibility $a\mid M$ and $a>1$ force $a\delta(1)=M$ and $\delta^H=\chi+\alpha$ for a linear character $\alpha$ of $H$. Reciprocity then implies $\delta=\alpha_J$, and hence
\[
 a=M,\qquad b(J)=1,\qquad
 (1_J)^H=1_H+\chi\alpha^{-1}.
\]
Lemma~\ref{lem:abelian-stabilizer} yields $h(H)\leq2$.

Now suppose $b(H)=M$. Equation~\eqref{eq:split-comparison} gives $a b(J)=M$ for every $\lambda$. Choose a character of $G$ of degree $M-1$ and a constituent $\lambda$ of its restriction to $V$. For this $\lambda$, the integer $a$ divides both $M-1$ and $M$, so $a=1$. Thus $M-1\in\cd(H)$. Since $[V,H]\neq1$, there is another $\lambda\in\Irr(V)$ with $a>1$: otherwise $H$ fixes every linear character of $V$ and therefore centralizes $V$. For this latter $\lambda$, use $a b(J)=M$ and a character of $H$ of degree $M-1$. The preceding induction argument again gives $h(H)\leq2$.

Finally, $V$ is abelian, so $h(G)\leq1+h(H)\leq3$.
\end{proof}

\begin{corollary}
Let $G=V\rtimes H$ be solvable, with $V$ abelian and $[V,H]\neq1$. If $B=b(H)$ and
\[
 \cd(G)=\cd(H)\cup\{B+1\},
\]
then $h(G)\leq3$. If in addition $h(G)=\vert\cd(G)\vert-1$, then $\vert\cd(G)\vert\leq4$.
\end{corollary}

\begin{proof}
The largest two distinct degrees of $G$ are $B$ and $B+1$. Apply Theorem~\ref{thm:split}.
\end{proof}

\section{Examples and sharpness}\label{sec:examples}

\begin{proposition}\label{prop:examples}
The following groups satisfy the hypotheses of Theorem~\ref{thm:main}.
\[
\begin{array}{c|c|c|c}
 G&\vert G\vert&\cd(G)&h(G)\\ \hline
 D_8&8&\{1,2\}&1\\
 \SL(2,3)&24&\{1,2,3\}&2\\
 \GL(2,3)&48&\{1,2,3,4\}&3
\end{array}
\]
Here $D_8$ denotes the dihedral group of order eight.
\end{proposition}

\begin{proof}
We compute the Fitting subgroups and character degrees directly. All matrices below are over $\F_3$. Set
\[
 i=\begin{pmatrix}0&1\\-1&0\end{pmatrix},\qquad
 j=\begin{pmatrix}1&1\\1&-1\end{pmatrix}.
\]
Then $i^2=j^2=-I$ and $ij=-ji$, so
\[
 Q=\langle i,j\rangle=\{\pm I,\pm i,\pm j,\pm ij\}
\]
is a quaternion group of order eight. The six elements $\pm i,\pm j,\pm ij$ are precisely the trace-zero matrices in $\SL(2,3)$. Indeed, a matrix $\left(\begin{smallmatrix}a&b\\c&-a\end{smallmatrix}\right)$ has determinant one exactly when $bc=-1-a^2$. For each of $a=0,1,-1$ there are two solutions for $(b,c)$. Conjugation by $\GL(2,3)$ preserves trace and determinant and fixes the scalar matrices $\pm I$. Hence it preserves $Q$, so $Q\normal\GL(2,3)$.

Conjugation permutes the three cyclic subgroups of order four in $Q$. With
\[
 t=\begin{pmatrix}1&1\\0&1\end{pmatrix},\qquad
 s=\begin{pmatrix}1&0\\0&-1\end{pmatrix},
\]
direct multiplication gives
\[
 i^t=ij,\quad j^t=-i,\qquad i^s=-i,\quad j^s=ij.
\]
Thus $t$ induces a three-cycle and $s$ a transposition on those subgroups. Since $Q$ acts trivially and $\vert\GL(2,3)\vert=48$, the kernel of this action is $Q$. It follows that
\begin{equation}\label{eq:small-quotients}
 \GL(2,3)/Q\cong S_3,\qquad \SL(2,3)/Q\cong C_3.
\end{equation}
Also
\begin{equation}\label{eq:quaternion-centralizer}
 C_{\GL(2,3)}(Q)=\{I,-I\}.
\end{equation}
To verify this, a matrix commuting with $i$ has the form $\left(\begin{smallmatrix}a&b\\-b&a\end{smallmatrix}\right)$; commuting also with $j$ forces $b=0$, so an invertible such matrix is scalar.

Let $X$ be either $\SL(2,3)$ or $\GL(2,3)$. These groups are solvable by \eqref{eq:small-quotients}. Their quotients by $Q$ have no nontrivial normal $2$-subgroup, so $O_2(X)=Q$. The normal subgroups $O_3(X)$ and $Q$ have coprime orders and therefore commute. Equation~\eqref{eq:quaternion-centralizer} gives $O_3(X)=1$. Since only the primes two and three divide $\vert X\vert$, it follows that $F(X)=Q$. The group $S_3$ has $F(S_3)=C_3$, since its normal subgroup of order three is its only nontrivial normal Sylow subgroup. Therefore
\[
 h(\SL(2,3))=1+h(C_3)=2,\qquad
 h(\GL(2,3))=1+h(S_3)=3.
\]

Since $Q/Q'\cong C_2\times C_2$, the group $Q$ has four linear characters. The sum of the squares of the irreducible character degrees then leaves exactly one irreducible character $\theta$ of degree two. The kernels of the three nonprincipal linear characters are its three cyclic subgroups of order four, so these characters form a single orbit of length three under either choice of $X$. The character $\theta$ is $X$-invariant.

First take $X=\SL(2,3)$. Inflation from $X/Q\cong C_3$ gives three characters of degree one. Each nonprincipal linear character of $Q$ has inertia group $Q$, and its induction gives the same irreducible character of degree three. For $\chi\in\Irr(X\mid\theta)$, write $\chi_Q=e_\chi\theta$. Frobenius reciprocity and the degree of $\theta^X$ give
\begin{equation}\label{eq:multiplicity-squares}
 \sum_{\chi\in\Irr(X\mid\theta)}e_\chi^2=\vert X:Q\vert.
\end{equation}
Here the right side is three, so there are three such characters, each of degree two. The full list of degrees, with multiplicity, is
\[
 1,1,1,2,2,2,3.
\]

Next take $X=\GL(2,3)$. Inflation from $S_3$ gives degrees $1,1,2$. Here $S_3/S_3'\cong C_2$ gives two linear characters, and the character degree sum of squares supplies its unique character of degree two. A nonprincipal linear character $\lambda$ of $Q$ has inertia group $T$ with $\vert X:T\vert=3$ and $T/Q\cong C_2$. It has two linear extensions to $T$. Explicitly, choose $u\in T\setminus Q$ and choose $z\in\C$ with $z^2=\lambda(u^2)$. Invariance of $\lambda$ shows that assigning the value $z$ or $-z$ to $u$ defines the two extensions. The Clifford correspondence gives two characters of $X$ of degree three. In \eqref{eq:multiplicity-squares}, the right side is now six. At least one $e_\chi$ equals one: otherwise each summand is at least four, there is at most one summand, and six would be a square. Hence $\theta$ extends to $X$. Gallagher's theorem then gives degrees $2,2,4$ above $\theta$, from the degrees $1,1,2$ of $S_3$. The full list is
\[
 1,1,2,2,2,3,3,4.
\]

Finally, $D_8$ is a nonabelian $2$-group, so $h(D_8)=1$. Its abelianization has order four, and the character degree sum of squares gives four linear characters and one character of degree two. All asserted degree sets and heights follow.
\end{proof}

\begin{remark}
The examples are not intended as a classification. If $A$ is any finite abelian group and $H\neq1$ is solvable, then
\[
 \cd(H\times A)=\cd(H),\qquad h(H\times A)=h(H).
\]
The first equality follows from the characters of a direct product. For the second, $F(X\times Y)=F(X)\times F(Y)$ gives $h(X\times Y)=\max\{h(X),h(Y)\}$ for solvable $X,Y$. Thus adjoining abelian direct factors preserves all the examples above.
\end{remark}

\end{document}